\documentclass[review]{elsarticle}

\usepackage[mathlines]{lineno}
\usepackage{lineno,hyperref}
\usepackage{amsmath}
\usepackage{cases}
\usepackage{subeqnarray}
\usepackage{amscd}
\usepackage{mathrsfs}
\usepackage{multirow}
\usepackage{amsfonts}
\usepackage{graphicx}
\usepackage{amsmath,amscd,stmaryrd,amssymb,array, amsfonts,amsmath,amssymb}
\usepackage{amsthm}
\usepackage{enumitem}
\usepackage{epstopdf}
\usepackage{caption}
\usepackage{subfigure}
\usepackage{float}
\usepackage{xcolor}
\usepackage[justification=centering]{caption}
\usepackage[top=3cm, bottom=3cm, left=2.8cm, right=2.8cm, footskip=2cm]{geometry}

\newtheorem{theorem}{Theorem}[section]
\newtheorem{proposition}[theorem]{Proposition}
\newtheorem{definition}[theorem]{Definition}

\newtheorem{lemma}[theorem]{Lemma}
\newtheorem{remark}[theorem]{Remark}

\allowdisplaybreaks[4]

\newcommand{\R}{\mathbb{R}}

\newcommand{\bbR}{{\mathbb R}}

\newcommand{\cC}{{\mathcal C}}

\newcommand{\cL}{{\mathcal L}}

\newcommand{\cK}{{\mathcal K}}

\newcommand{\sB}{{\mathscr B}}

\newcommand{\sU}{{\mathscr U}}

\newcommand{\sS}{{\mathscr S}}

\def\mb{\mbox}
\newcommand{\mB}{\mb{B}}

\def\be{\begin{equation}}
\def\ee{\end{equation}}
\def\bes{\begin{equation*}}
\def\ees{\end{equation*}}

\def\ba{\begin{array}}
\def\ea{\end{array}}
\def\benu{\begin{enumerate}}
\def\eenu{\end{enumerate}}
\def\bt{\begin{theorem}}
\def\et{\end{theorem}}
\def\bp{\begin{proposition}}
\def\ep{\end{proposition}}
\def\bl{\begin{lemma}}
\def\el{\end{lemma}}
\def\br{\begin{remark}}
\def\er{\end{remark}}
\def\bd{\begin{definition}}
\def\ed{\end{definition}}

\def\a{\alpha}
\def\b{\beta}

\def\de{\delta}

\def\lam{\lambda}

\def\ve{\varepsilon}
\def\sig{\sigma}

\def\gam{\gamma}
\def\vp{\varphi}
\def\vt{\vartheta}

\def\A{\forall}
\def\ol{\overline}
\def\ul{\underline}

\def\w{\omega}
\def\0{\theta}

\def\.{\cdot}
\def\~{\tilde}

\def\ra{\rightarrow}

\def \de{\delta}

\def\8{\infty}
\def\X{\times}
\def\({\left(}
\def\){\right)}
\def\[{\left[}
\def\]{\right]}
\def\<{\langle}
\def\>{\rangle}
\def\|{\Vert}

\def\Hs{\hspace{1cm}}\def\hs{\hspace{0.5cm}}
\def\Vs{\vskip8pt}\def\vs{\vskip4pt}

\def\({\left(}
\def\){\right)}
\def\kp{\kappa}

\begin{document}

\begin{frontmatter}
\title{
A Retarded  Gronwall-Bellman-type Inequality with Unbounded Time-varying  Delay and  its Applications in Stability Analysis}

\author[mymainaddress]{Mengran Li}
\ead{lmrmath@tju.edu.cn}

\author[mymainaddress]{Desheng  Li\corref{mycorrespondingauthor}}
\cortext[mycorrespondingauthor]{Corresponding author}
\ead{lidsmath@tju.edu.cn}

\address[mymainaddress]{School of Mathematics,  Tianjin University, Tianjin 300072,  China}

\begin{abstract}
We  establish some  uniform decay estimates for solutions of the retarded Gronwall-Bellman-type integral inequality with unbounded time-varying delay:
\bes
y(t)\leq E(t,\tau)\|y_{\tau}\|_{\mathcal{C}_\tau}+\int_{\tau}^{t}K(t,s)\|y_s\|_{\mathcal{C}_s}ds+\rho,\Hs \forall t\geq \tau\geq 0.
\ees
  Our results provide an alternative effective  approach and a unified framework for stability (particularly robust stability) analysis for delay differential systems.  As examples,  we consider the well-known Mackey-Glass (M-G) equations and the Cohen-Grossberg (C-G) neural networks involving  unbounded time-varying delays. First, we  establish some new results on asymptotic stability for a class of  general  M-G equations and give a positive answer to an open problem in the literature concerning an abstract M-G equation under reasonable conditions.
Then we discuss various robust stability properties of the C-G neural networks such as bounded input-bounded state (BIBS) stability,  uniform asymptotic gain (UAG) property and input-to-state stability (ISS) under less restrictive  assumptions.

\end{abstract}
\end{frontmatter}

\section{Introduction}
The presence of time delays is an inevitable phenomenon in most control systems. This is because that on one hand, delays naturally appear in numerous mathematical models from various areas such as physics, chemical processes, population dynamics,  biology, neural networks, and socioeconomics; on the other hand,
the unavailability of current states for measurement in control design and signal transmission lags also introduce time delays into the systems under consideration. It has long been recognized  that time delays can degrade system performance and even cause instability. The stability analysis of delay systems is therefore of crucial importance.

Over the past several decades, input-to-state stability (ISS) has emerged as an important and widely studied stability concept. It is actually the generalization of the global asymptotic stability for equilibria of systems, and covers many stability notions as particular cases.  In \cite{TE}, the author  first extended the concept of ISS to time-delay systems. Since then a large amount of excellent works on ISS for time-delay systems has appeared. We refer the reader to \cite{Cha} for a systematic survey on this topic. One of the most commonly used approaches in this area is to utilize the classical Lyapunov-Krasovskii functional method or  Lyapunov-Razumikhin's theorem as well as  their variants.
While this approach  can successfully determine stability properties of systems without solving the system equations, it faces challenges in constructing suitable Lyapunov-like functions and high computational complexity.
(We mention that a nonautonomous system may have no  Lyapunov-like functions.)
What's more,  even if in the case of bounded delay,
in many circumstances it was  assumed  that the delay functions $r(t)$ are differentiable  with $|\dot{r}(t)|\leq \theta<1$ (see e.g. \cite{Cln,MMN,SDSWW,ZKD} etc.) In practice, however, a delay function $r(t)$ may change dramatically with $|\dot{r}(t)|$ being difficult to measure precisely.

The Halanay inequality is widely recognized as another most  effective tool for analyzing the stability of delay systems \cite{Halanay}. In the past two decades there have appeared many nice works on the differential and integral extensions of the inequality in the case of bounded delays; see e.g. \cite{ChenH,DHS,LLJ,LHS} and references therein.
These generalized inequalities  can significantly simplify computations and, in some circumstances, even allow us to perform stability analysis of a delay system just like we are in the situation of a non-delayed one.

The origin of unbounded delay equations can be traced back to the works in \cite{Vol1,Vol2}. Since then, unbounded delay has  been widely applied in mathematical modeling in various fields, and the study of their related theory has evolved into an independent branch of modern mathematics \cite{AAA,CTP,CorLa,CFZSH,CWGBH,FCJ,GH,LWZ,SX,Zeng,ZWL}. In contrast to the case of bounded delay, the investigation of systems with unbounded delay is much more difficult. Since in most cases the conventional Lyapunov functional methods fail to work, one has to fall back on suitable differential or integral inequalities. Although there have been many efforts on the extension of the Halanay-type inequalities to the case of unbounded delay (see e.g. \cite{HPT,LLC,PZMLW,Wen} and references therein), the existing results seem to be far from being adequate for the stability analysis of systems with unbounded delay.

This  paper is concerned with a general retarded  Gronwall-Bellman-type inequality and its applications to stability analysis for nonlinear systems involving unbounded time-varying delay. The inequality considered here is as below:
\be\label{e0}
\left\{\ba{ll}y(t)\leq E(t,\tau)\|y_{\tau}\|_{\cC_\tau}+\int_{\tau}^{t}K(t,s)\|y_s\|_{\cC_s}ds+\rho,\Hs \forall\,t\geq \tau\geq 0,\\[1ex]
y(s)=\phi(s),\Hs s\in[-r^*,0],\ea\right.
\ee where $\rho\geq 0$ is a constant, $\cC_t=C[-r(t),0]$, and $r(t)$ is a given {\em delay function}, which is assumed to be  a nonnegative continuous function on $\R_+$ satisfying that  \be\label{e:1.2}
\inf\{t-r(t):\,\,t\geq0\}:=-r^*>-\8.\ee
 $y$ is  a nonnegative and continuous function on $[-r^*,+\8)$, which will be referred to as a {\em solution} of \eqref{e0}. For $t\geq 0$, $y_t\in\cC_t$ denotes the {\em history} of $y$ on $[t-r(t),t]$, \be
y_{t}(s)=y(t+s),\Hs s\in[-r(t),0].
\ee
When $r(t)$ is bounded, \eqref{e0} has already been addressed extensively in a recent work \cite{LLJ} in a  more general form.  Under some less restrictive conditions on the decay factor $E$ and the integral kernel $K$, the authors  established some uniform decay estimates for its solutions, which turned out to be very effective in the qualitative study of delay differential  systems (see the application part in \cite[Sections 3-4]{LLJ}). In this present work, we try to extend the main results in \cite{LLJ} to the case of unbounded time-varying delays by improving the arguments in \cite{LLJ} and developing some new iteration techniques. It is worth mentioning that when one comes back to the situation of bounded delays, part of our results give some refined versions for the corresponding ones in \cite{LLJ}. 

Let us give a rough description of our results on inequality \eqref{e0}. 
We always assume that  $E$ and  $K$ are {\em bounded nonnegative measurable functions} on $\mathbb{R}_+^2$ satisfying
\be\label{e4}
\lim_{t\ra+\8}E(t,s)=0,\Hs \A\,s\in\bbR_+,
\ee and
\be\label{e1}
\kp:=\sup_{t\geq 0}\int_0^t K(t,s) ds <1.
\ee
\benu
\item[$\bullet$] Under the above hypotheses  we establish a uniform boundedness estimate for  \eqref{e0}  without  any additional requirement on the delay function $r(t)$.
\item[$\bullet$] If $r(t)$ satisfies that $t-r(t)\ra+\8$ as $t\ra+\8$, we give a uniform decay estimate and its refined version via $\cK\cL$-functions.
 \item[$\bullet$]   If $r(t)$ satisfies a slightly stronger growth restriction:
 \bes t-r(t)\geq ct^\de,\Hs t>t^*\geq 0\ees for some  $c>0$ and $0<\de<1$, then we prove  an  $\frac{1}{\ln^p t}$-decay estimate result.

\eenu
We stress  that  the requirement $\kp<1$ on the integral kernel $K$ is in some sense optimal and could not be further relaxed   in the general case; see \cite[Remark 1.5]{LLJ} and Remark \ref{r:3.1} below.

Applications of theoretical results are always of particular interest.  As will be seen, this work actually offers a unified and easily verifiable framework for the stability analysis of nonlinear systems with unbounded time-varying delays without any requirement on the regularity of delay functions.

As our first example, we consider a generalized  Mackey-Glass (M-G) equation with two unbounded time-varying delays.  Such a model was first  proposed by Mackey and Glass in their remarkable work \cite{Mack} to describe the hematopoiesis process characterized by a single-humped production rate. In the past decades M-G equations  have found many other important applications in various  areas such as chaotic control and signal transmission. This aroused an increasing interest in the study of the dynamical behavior of them; see e.g. \cite{BBI,BB,Col,TYX}.
Here we establish some new results concerning  asymptotic stability of our model under less restrictive conditions by utilizing the Gronwall-Bellman-type inequality \eqref{e0}.

Our second example is an abstract M-G equation. As far as it is concerned, we give a positive answer to an open problem proposed by Berezansky et al. in \cite{BBI} under reasonable assumptions on the nonlinearities.

The third example concerns  the well-known  Cohen-Grossberg (C-G) neural networks with unbounded time-varying delays.
We make a systematic discussion on their stability properties  and establish new results which clearly reveal how different conditions on the delay function lead to various stability properties, including the bounded input-bounded state (BIBS) stability, the linear uniform asymptotic gain (LUAG) property, and the input-to-state stability (ISS).

\vs
The remainder of this paper is organized as follows. Section \ref{s:pre} consists of  some  fundamental function spaces, concepts and notations used throughout the paper. Sections \ref{s:mts}-\ref{s:s5} are devoted to the Gronwall-Bellman-type inequality \eqref{e0}. Section \ref{s:6} concerns the stability analysis of M-G equations. In Section \ref{s:app} we discuss the stability properties of the C-G neural networks.

\section{Preliminary}\label{s:pre}

Let $\R^n$ be the $n$-dimensional real vector space, and $\R^n_+$ be its nonnegative orthant. Throughout this paper, $\|\.\|$ denotes the usual Euclidean norm on $\R^n$ or $\R^m$. The index set $\{1,2,\cdots,n\}$ is denoted by $\mathscr{N}_n$. The superscript $^T$ represents the transpose of a vector or matrix.

The following classes of comparison functions are useful \cite{KHALIL,Sontag2}. A {\em class $\mathcal{K}$ function} is a function $\gam:\R_+\ra \R_+$ which is continuous, strictly increasing, and satisfies $\gam(0)=0$. It is said to belong to {\em class $\mathcal{K}_{\8}$} if $\gam$ is unbounded. Moreover, a continuous function $\beta:\R_+^2\ra\R_+$ is said to belong to {\em class $\mathcal{KL}$} if, for each fixed $t$, $\beta(\.,t)\in \mathcal{K}$ and, for each fixed $s$, $\beta(s,\.)$ is decreasing and $\lim_{t\ra+\8}\beta(s,t)=0$.
\vs

Consider the abstract system:
\be\label{e:2.1}
      \dot{x}(t)=F(t,x,x_t,u(t)),\Hs t>0.
\ee
Here $x(t)\in\R^n$ is the state variable, $u:\R_+\ra \R^m$ represents external inputs or disturbances,
$r(t)=(r_1(t),\cdots,r_n(t))^T\in\R^n$ is the vector of time-varying delays $r_i(t)$  satisfying \bes\min_{i\in\mathscr{N}_n}\inf_{t\geq 0}\{t-r_i(t)\}:=-r^*>-\8,\ees and $F\in C\(\R_+\X\R^n\X\mathscr{X}\X\R^m;\,\R^n\)$, where $\mathscr{X}=\prod_{i=1}^n \cC^i_t$ (where $\cC_t^i=C[-r_i(t),0]$), and
\bes\ba{ll}
\|\phi\|_{\mathscr{X}}=\(\sum_{i=1}^n\|\phi_i\|_{\cC_t^i}^2\)^{1/2},\Hs \A\,\phi=(\phi_1,\phi_2,\cdots,\phi_n)\in \mathscr{X}.\ea
\ees

We assume
$F(t,0,0,0)\equiv 0$, so that $x=0$ is always an equilibrium of the input-free system
\be\label{e:uin}
\dot{x}(t)=F(t,x,x_t,0).
\ee

In this work, by an {\em admissible input} we mean a measurable and essentially bounded function $u:\R_+\ra \R^m$ whose norm is given by
$
\|u(\.)\|_{\8}=\operatorname{ess\,sup}_{t\geq 0}\|u(t)\|.
$
Denote by $\sU$ the set of all admissible inputs, and let
\bes
\sU_0=\{u\in\sU:\,\,\lim_{t\ra+\8}u(t)=0\}.
\ees

Let $\cC^n=C([-r^*,0];\R^n)$. Suppose that for every $\phi\in \cC^n$ and $u\in \sU$,
system \eqref{e:2.1} admits a unique solution $x(t):=x(t;\phi,u)$ on $[-r^*,+\8)$ with initial data $\phi$, i.e.,
\be\label{e:2.2}
           x(s)=\phi(s),\Hs s\in [-r^*,0].
\ee
\vs

The following  notions concerning stability and robust stability properties of \eqref{e:2.1} and the input-free system \eqref{e:uin} are adopted from \cite{Cha,KHALIL,Sontag2} etc.

\bd\label{d:cics}
System \eqref{e:2.1} is called to have the converging input-converging state (CICS) property, if for any initial state $\phi\in \cC^n$ and admissible input $u\in\sU_0$, we have
$
\lim_{t\ra+\8}x(t;\phi,u)=0.
$
\ed

\bd System \eqref{e:2.1} is said to have the bounded input-bounded state (BIBS) stability, if there exist $\gam_1, \gam_2\in\mathcal{K}_{\8}$ such that for $\phi\in\cC^n$, $u\in\sU$,
\bes
\|x(t;\phi,u)\|\leq \gam_1(\|\phi\|_{\cC^n})+\gam_2(\|u\|_{\8}).
\ees
\ed

\bd
We say that system \eqref{e:2.1} possesses the uniform asymptotic gain (UAG) property, if there exists a function $\gam\in\mathcal{K}_{\8}$ such that for every $\ve>0$ and every $R>0$, there exists $T=T(\ve,R)>0$ such that for all initial states $\phi\in\cC^n$ with $\|\phi\|_{\cC^n}\leq R$ and all inputs $u\in\sU$,
\bes
\|x(t;\phi,u)\|< \gam(\|u\|_{\8})+\ve,\Hs t>T.
\ees

If the function $\gam$ can be chosen to be linear, then we say that the system has  the linear uniform asymptotic gain (LUAG) property.
\ed

\br The notion of LUAG property in the above terminology is introduced  by the authors.
\er
\vs
\bd
We say that system \eqref{e:2.1} is input-to-state stable (ISS) if there exist a class $\mathcal{KL}$ function $\beta$ and a class $\mathcal{K}_{\8}$ function $\gam$ such that for every  $\phi\in\cC^n$ and $u\in\sU$,
\be\label{e:iss}
\|x(t;\phi,u)\|\leq \beta(\|\phi\|_{\cC^n},t)+\gam(\|u\|_{\8}),\Hs \forall\,t\geq 0.
\ee
\ed

For system \eqref{e:2.1} without inputs (i.e., the input-free system \eqref{e:uin}), we employ class $\mathcal{KL}$ functions to define the global asymptotic stability of the equilibrium $x=0$.
\begin{definition}
The origin of system \eqref{e:2.1} is said to be globally asymptotically stable in the absence of an input (0-GAS) if the origin of the input-free system \eqref{e:uin} is globally asymptotically stable (GAS), i.e., there exists $\beta\in\mathcal{KL}$ such that for all $\phi\in\cC^n$,
\begin{equation}
\|x(t;\phi,0)\|\leq \beta(\|\phi\|_{\cC^n}, t),\Hs \forall\,t\geq 0.
\end{equation}
\end{definition}
\vs
In the past two decades the $\mu$-stability  has received much attention particularly for nonlinear systems with unbounded time-varying delays (see e.g. \cite{CL,CTP,CWGBH,FCJ} and references cited therein). It is a natural generalization of exponential asymptotic stability. Here we extend this notion to ISS   for system \eqref{e:2.1}.

Let $\mu:\R_+\ra (0,+\8)$ be a  continuous and monotone function on $\R_+$.


\bd We say that system \eqref{e:2.1} is $\mu$-ISS, if there exists a constant $M>0$ as well as a class $\mathcal{K}_{\8}$ function $\gam$ such that
\be\label{e:2.5}
\|x(t;\phi,u)\|\leq M\|\phi\|_{\cC^n}\mu^{-1}(t)+\gam(\|u\|_{\8}),\Hs \forall\,t\geq 0,\,\, \phi\in\cC^n,\,\,u\in\sU.
\ee
\ed

\begin{remark}\label{r:2.7}
For the input-free system \eqref{e:uin}, the notion of $\mu$-ISS given above  reduces to a stronger version of $\mu$-stability defined in \cite[Def. 3]{CTP} for equilibria of nonlinear systems. We mention that in \cite{CTP}, the term $M\|\phi\|_{\cC^n}$ in \eqref{e:2.5}  was replaced by $M=M(\phi)$; furthermore, it was required that $\mu(t)\ra+\8$ as $t\ra+\8$.
Here we stress the dependence of the decay rate on the initial data. We also drop the requirement $\mu(t)\ra+\8$, so that the notion given here could cover more cases. For instance, if one takes $\mu(t)\equiv 1$, then the $\mu$-ISS reduces to a semi-linear BIBS property.
\end{remark}
\vs

\begin{theorem}(See \cite[Chap. 4]{Cha})\label{th:eee}
The relationships among the above stability concepts are:
\begin{enumerate}
\item[(i)]
$ISS\Rightarrow $0-$GAS$;\hs (ii)\,\,\,$ISS\Rightarrow CICS$;
\hs (iii)\,\,\,$ISS\Rightarrow BIBS$;
\hs (iv)\,\,\,$ISS\Leftrightarrow$ $UAG$.
\end{enumerate}
\end{theorem}

\section{Gronwall-Bellman-type Inequality with Arbitrary Delay: A Boundedness Estimate}\label{s:mts}
In this section we establish a uniform boundedness estimate for the solutions of a weaker version of the retarded Gronwall-Bellman-type inequality \eqref{e0}:
 \be\label{e:3.1}
\left\{\ba{ll}y(t)\leq \vartheta\|\phi\|_{\cC}+\int_0^tK(t,s)\|y_s\|_{\cC_s}ds+\rho,\Hs 0\leq t<T,\\[1ex]
y(s)=\phi(s),\Hs s\in[-r^*,0],\ea\right.
\ee
where $\vartheta>0$ is a constant.

Hereafter we denote $\cC=C[-r^*,0]$, which is equipped with the usual norm $\|\.\|_\cC$. Set
\be\label{e:c+}\cC_+=\{\psi\in\cC:\,\,\psi(s)\geq 0\,\,(s\in[-r^*,0])\}.\ee
\begin{theorem}\label{th:1.1}
Suppose $\kp<1$. Then for all $\phi\in\cC_+$, the solutions $y$ of \eqref{e:3.1} satisfy that
\be\label{e9}
\|y_t\|_{\cC_t}\leq \a\|\phi\|_{\cC}+\zeta\rho,\Hs \forall\,t\in[0,T),
\ee
where $\a=\max\{\vt/({1-\kp}),1\}$ and $\zeta=1/(1-\kp)$.
\end{theorem}
\noindent{\bf Proof.}\,\, Let $\phi\in\cC_+$, and  $y$ be a solution of \eqref{e:3.1}. We first prove a weaker conclusion:
\bes\label{e:yb}
y(t)\leq (\a+1)(\|\phi\|_{\cC}+1)+\zeta\rho,\Hs \forall\, t\in\[0,T\).
\ees
Suppose not. There would  exist $\tau\in(0,T)$ such that
\bes
y(t)\leq  \a'(\|\phi\|_{\cC}+1)+\zeta\rho\,\,( t\in[0,\tau)),\hs y(\tau)=\a'(\|\phi\|_{\cC}+1)+\zeta\rho,
\ees
where $\a'=(\a+1)$.
Using \eqref{e:3.1} we then obtain that
\bes
\begin{aligned}
\a'(\|\phi\|_{\cC}+1)+\zeta\rho&=y(\tau)\\
&\leq \vt\|\phi\|_{\cC}+\int_0^{\tau}K(\tau,s)\|y_s\|_{\cC_s} ds+\rho\\
&\leq \vt(\|\phi\|_{\cC}+1)+\kp\(\a'(\|\phi\|_{\cC}+1)+\zeta\rho\)+\rho\\
&\leq (\vt+\kp\a')(\|\phi\|_{\cC}+1)+(\kp\zeta+1)\rho.
\end{aligned}
\ees
Since $\kp\zeta+1=\zeta$, it follows that $\a'\leq \vt+\kp\a'$, i.e.,
\bes
\a'\leq \frac{\vt}{1-\kp}\leq \a,
\ees
which contradicts the definition of $\a'$.

Now let us complete the proof of Theorem \ref{th:1.1}. It can be assumed that  there exists $t\in(0,T)$ such that
$y(t)>\|\phi\|_{\cC}+\zeta\rho;$ otherwise we are done. For any $\ve>0$, set
\bes
N_\ve=\(\sup_{t\in[0,T)}\|y_t\|_{\cC_t}-\zeta\rho\)/(\|\phi\|_{\cC}+\ve).
\ees
That is, $N_\ve$ is chosen such that
\bes\sup_{t\in[0,T)}\|y_t\|_{\cC_t}=N_{\ve}(\|\phi\|_{\cC}+\ve)+\zeta \rho.\ees In what follows we show that
\bes\label{e:3.3}N_{\ve}\leq \a,\Hs \A\,\ve>0,\ees
from which    the  conclusion \eqref{e9} then immediately follows.

For any sufficiently small $0<\delta<\zeta\rho$, we can choose a $0<\eta_0<T$ such that \bes y(\eta_0)>\sup_{t\in[0,T)}\|y_t\|_{\cC_t}-\delta.\ees
Then by \eqref{e:3.1} one finds that
\bes
\begin{aligned}
N_{\ve}(\|\phi\|_{\cC}+\ve)+\zeta\rho-\delta<y(\eta_0)&\leq \vt\|\phi\|_{\cC}+\int_0^{\eta_0}K(\eta_0,s)\|y_s\|_{\cC_s}ds+\rho\\
&\leq \vt\|\phi\|_{\cC}+\kp\sup_{t\in[0,T)}\|y_t\|_{\cC_t}+\rho\\
&\leq \vt(\|\phi\|_{\cC}+\ve)+\kp\(N_{\ve}(\|\phi\|_{\cC}+\ve)+\zeta\rho\)+\rho.
\end{aligned}
\ees
Setting $\delta\ra0$, we arrive at
\bes
N_{\ve}(\|\phi\|_{\cC}+\ve)+\zeta\rho\leq (\vt+\kp N_{\ve})(\|\phi\|_{\cC}+\ve)+(\kp\zeta+1)\rho.
\ees
Noticing that $\zeta=\kp\zeta+1$, we deduce by the above inequality   that
$N_{\ve}\leq \vt+\kp N_{\ve},$ and hence
\bes N_{\ve}\leq \frac{\vt}{1-\kp}\leq \a.
\ees
The proof of the theorem is complete.
\hfill$\square$

\br\label{r:3.1} The smallness requirement $\kp<1$ in Theorem \ref{th:1.1} is actually optimal in some sense.
This can be seen from the simple example of scalar equation below:
\be\label{e:3a1}\dot x=-ax+bx(t-r)+\rho,\Hs t>0,
\ee
where $a,b>0$ and $r,\rho\geq 0$ are constants. By the constant variation formula, the solution of the equation reads
\bes
x(t)=x(0)e^{-at}+b\int_0^te^{-a(t-s)}x(s-r)ds+\frac{\rho}{a}\(1-e^{-at}\),\Hs t\geq 0,
\ees
from which it can be easily seen that $y(t):=|x(t)|$ satisfies that
\bes\label{e:3a3}
y(t)\leq y(0)e^{-at}+b\int_0^te^{-a(t-s)}\|y_s\|_{\cC} ds+\frac{\rho}{a},\Hs t\geq 0,
\ees
where $\cC=C[-r,0]$. Simple calculations show that the corresponding constant $\kp={b}/{a}$. Clearly \bes \kp<1\Longleftrightarrow a>b.\ees
Hence one concludes that if $a>b$ then all solutions of \eqref{e:3a1} are bounded.


However, if $a<b$ then the equation has a positive eigenvalue; see
e.g. Kuang \cite[Chap. 3, Sect. 2]{Kuang}. Hence in case $\rho=0$,  we infer from basic knowledge on the geometric  theory on linear evolution equations that   \eqref{e:3a1} has at least a solution $x(t)$ which  is unbounded as $t\ra +\8$.

In the case where $a=b$, one trivially checks that $x(t)={t}/{2}+1$ is a solution of the equation
\bes
 \dot x=-x+x(t-1)+1,
\ees
which goes to $+\8$ as $t\ra+\8$.

  This simple example  indicates that in both cases $\kp>1$ and $\kp=1$,
the conclusion in Theorem \ref{th:1.1} can fail to be true.
\er

\br\label{r:3.2} {In case $\rho=0$ and $T=+\8$, inequality \eqref{e:3.1} reads as
\be\label{e:3.1b}
y(t)\leq \vt\|\phi\|_{\cC}+\int_0^tK(t,s)\|y_s\|_{\cC_s}ds,\Hs t\geq 0.
\ee}
One may expect that a function $y$ satisfying this inequality  with $\kp<1$ goes to $0$ as $t\ra+\8$. Unfortunately, in general this fails to be true either.
For instance, consider the scalar  equation
\bes\label{e:3a2}\dot x=-x+\frac{1}{2}x(t-r(t)).
\ees
One trivially checks by very standard argument  that any positive solution of the equation fulfills  \eqref{e:3.1b}
with $\kp<1$. However, if we take $r(t)=t$, then the equation reduces to
\bes \dot x=-x+\frac{1}{2}x(0).
\ees
 The solution of the equation with initial value $x(0)=x_0$ is $x(t)=x_0e^{-t}+{x_0}/{2}$. Clearly $x(t)\ra {x_0}/{2}\ne 0$ as $t\ra+\8$ unless $x_0=0$.
\er

\Vs
\section{The Case $t-r(t)\ra+\8$: A Uniform Decay Estimate}\label{s:de}
Now we come back to the stronger version \eqref{e0} of the retarded Gronwall-Bellman-type inequality. Our main purpose is to  establish some new  decay estimates for the  solutions $y(t)$ of \eqref{e0} in case
\be\label{e:4.0}t-r(t)\ra+\8\hs\mb{as }t\ra+\8.\ee

 {Let $\cC=C[-r^*,0]$, and $\cC_+=\{\phi\in\cC:\,\,\phi\geq 0\}$.}
Denote by $\ol \mB_\cC(R)$ and $\ol \mB_{\cC_+}(R)$ the closed balls in $\cC$ and $\cC_+$ respectively centered at $0$ with radius $R>0$.

Given $\phi\in\cC_+$, denote by $\sS(\phi)$  the solution set of \eqref{e0} with initial value $\phi$.
\subsection{Main result}\label{s:4.1}
 We show that if $r(t)$ satisfies \eqref{e:4.0}, {all solutions of \eqref{e0}} are not only bounded, but also enter a bounded region ultimately (in a uniform manner with respect to initial values in bounded sets). More precisely, we have
\bt\label{th:1.2}
Assume $E(t,s)$, $K(t,s)$ and  $r(t)$ satisfies the hypotheses in \eqref{e4}, \eqref{e1} and \eqref{e:4.0}.  Then for any $R,\ve>0$, there exists $T>0$ such that
\be
\|y_t\|_{\cC_t}< \zeta\rho+\ve,\Hs t>T
\ee
for all $y\in\sS(\phi)$ with $\phi\in \ol \mB_{\cC_+}(R)$, where $\zeta=1/(1-\kp)$,  and $\kp$ is the constant in \eqref{e1}.
\et
\Vs
\noindent{\bf Proof.}\,\, We first show that for any solution $y$ of \eqref{e0},
\be\label{e3}
\limsup_{t\ra+\8}\|y_t\|_{\cC_t}\leq\zeta\rho.\ee We argue by contradiction and suppose \bes \limsup_{t\ra+\8}\|y_t\|_{\cC_t}=\zeta\rho+\delta_0\ees for some $\delta_0>0$. Then  for any $\ve>0$, there exists $\tau>0$ sufficiently large such that
\bes\|y_t\|_{\cC_t}\leq \zeta\rho+\delta_0+\ve,\Hs \forall\,t\geq \tau.\ees Since $t-r(t)\ra+\8$ as $t\ra+\8$, we can choose a sequence $\tau_n\ra+\8$ such that \bes\lim_{n\ra\8}y(\tau_n)=\zeta\rho+\delta_0.\ees Then for $\tau_n>\tau$, by \eqref{e0} it holds that
\bes
\begin{aligned}
y(\tau_n)&\leq E(\tau_n,\tau)\|y_{\tau}\|_{\cC_\tau}+\int_{\tau}^{\tau_n}K(\tau_n,s)\|y_s\|_{\cC_s}ds+\rho\\
&\leq E(\tau_n,\tau)\|y_{\tau}\|_{\cC_\tau}+\kp(\zeta\rho+\delta_0+\ve)+\rho.
\end{aligned}
\ees
Letting $n\ra\8$ and $\ve\ra 0$, we obtain that
\bes\zeta\rho+\delta_0\leq (\kp\zeta+1)\rho+\kp\delta_0.\ees By the definition of $\zeta$, this implies that $\kp\geq 1$ and leads to a contradiction. Hence  \eqref{e3} holds true.

Now let $R>0$, and denote
\be\label{e:BR}
\sB_{R}=\{y\in \sS(\phi):\,\,\,\|\phi\|_{\cC}\leq R\}.
\ee
By Theorem \ref{th:1.1},  we have
\bes\|y_t\|_{\cC_t}\leq \a R+\zeta\rho,\Hs \A\,t\geq 0,\,\,y\in \sB_R.$$  Define a function $y^*(t)$ on $[-r^*,+\8)$ by $$y^*(t)=\sup_{y\in \sB_R}y(t),\Hs \forall\,t\geq -r^*.\ees Then $y^*(t)$ is a nonnegative bounded function. We claim that $y^*$ is also  measurable.
Indeed, for any $a\in\mathbb{R}^+$, observing that
\bes\{t\in[-r^*,+\8):\,\, y^*(t)>a\}=\bigcup_{y\in \sB_R}\{t\in [-r^*,+\8):\,\, y(t)>a\},\ees we deduce that $\{t\in[-r^*,+\8):\,\, y^*(t)>a\}$ is a measurable set, which justifies our claim.

For $t\geq 0$, denote by $y_t^*$ the lift of $y^*$ in the space of measurable functions, i.e.,
\bes y_t^*(s)=y^*(t+s),\Hs s\in[-r(t),0].\ees
For simplicity, we use the same notation $\|y_t^*\|_{\cC_t}$ to denote
the supremum norm of $y_t^*$,
\bes \|y_t^*\|_{\cC_t}=\sup_{-r(t)\leq s\leq0}y_t^*(s),\Hs t\geq 0.\ees
Then one can easily check that $\|y_t^*\|_{\cC_t}=\sup_{y\in\sB_R}\|y_t\|_{\cC_t}$. Since $\|y_t\|_{\cC_t}$ is continuous in  $t$ on $[0,+\8)$, it follows that for each $y\in \sB_R$, the function  $\varphi(t):=\|y_t^*\|_{\cC_t}$ is measurable on $[0,+\8)$.

By \eqref{e0}, for any $y\in\sB_{R}$,
\be\label{e2}
y(t)\leq E(t,\tau)\|y_{\tau}^*\|_{\cC_\tau}+\int_{\tau}^t K(t,s)\|y_s^*\|_{\cC_s}ds+\rho,\Hs \forall t\geq \tau\geq0.
\ee
Taking the supremum over $y \in \sB_R$ on the left-hand side of \eqref{e2} yields
\bes
y^*(t)\leq E(t,\tau)\|y_{\tau}^*\|_{\cC_\tau}+\int_{\tau}^t K(t,s)\|y_s^*\|_{\cC_s}ds+\rho.
\ees
Repeating the same argument as in the proof of \eqref{e3} to $y^*(t)$ (we mention that the continuity of $y$ was in fact not used in the argument therein), one concludes  that
\bes \limsup_{t\ra+\8}\|y^*_t\|_{\cC_t}\leq\zeta\rho.\ees
Hence for any $\ve>0$, there exists $T>0$ such that
\bes
\|y^*_t\|_{\cC_t}<\zeta\rho+\ve,\Hs \forall\,t> T.
\ees
Consequently
\be\label{e:br}
\|y_t\|_{\cC_t}\leq \|y^*_t\|_{\cC_t}< \zeta\rho+\ve,\Hs {\forall\,y\in{\sB_R},\,t> T}.
\ee
This completes the proof of Theorem \ref{th:1.2}.\hfill$\Box$
\subsection{A refined version of Theorem \ref{th:1.2} via $\mathcal{KL}$-functions}
In what follows we give a more refined version of Theorem \ref{th:1.2} via $\mathcal{KL}$-functions.
\bt\label{p:3.3}
Assume the hypotheses in  Theorem \ref{th:1.2}. Then
there exists $\b\in \mathcal{KL}$ such that
\be\label{e:ykl}
\|y_t\|_{\cC_t}\leq \b(\|\phi\|_{\cC},t)+ \zeta\rho,\Hs \A\,t\geq 0,\,\,y\in \sS(\phi),\,\,\phi\in\cC_+.
\ee
\et
\noindent{\bf Proof.}\,\,
We split the argument into two steps.
\vs
{\bf Step 1.} We first construct  a family of maps $\{T_R\}_{R>0}$, where $T_R:(0,+\8)\overset{\mb{\footnotesize onto}}\longrightarrow(0,+\8)$ for each $R>0$, with the following properties:
\begin{enumerate}
\item[\bf{(i)}]For each fixed $R>0$, the map $s\mapsto T_R(s)$ is continuous, strictly decreasing, and  $\lim_{s\ra+\8}T_R(s)=0$; furthermore, we have { for all $y\in\sB_R$, where  $\sB_R$ is as defined in \eqref{e:BR}, that
    \be\label{e:y0}
    \|y_t\|_{\cC_t}\le s+\zeta\rho, \Hs \forall\,t\geq T_{R}(s),\,\,s>0.   \ee
   }
\item[\bf{(ii)}]For each fixed $s>0$, the map $R\mapsto T_{R}(s)$ is strictly increasing and {satisifies }$\lim_{R\ra+\8}T_{R}(s)=+\8$.
\end{enumerate}
For this purpose, for any $R,s>0$,  define
\bes
\tilde{T}_{R}(s)=\inf\{\tau\geq0: \,\,\, \|y_t\|_{\cC_t}\leq s+\zeta\rho,\,\, \forall\,t\geq\tau,\,y\in \sB_R\}.
\ees
From \eqref{e:br} it can be seen  that $\~{T}_{R}(s)$ is well-defined. Moreover, one can easily verify that $\~{T}_{R}(s)$ satisfies the following monotonicity properties:
\be\label{e:TRM}
 {\~{T}_{R_1,s}}\leq \~{T}_{R_2,s},\Hs  \forall\,R_1\leq R_2,
\ee
and
\be\label{e:TSM}
\~{T}_{R,s_1}\geq \~{T}_{R,s_2},\Hs \forall\,s_1\leq s_2.
\ee
By virtue of Theorem \ref{th:1.1},  we have for each fixed $R>0$ that
\be\label{e:TRSL}
\lim_{s\ra+\8}\~{T}_{R}(s)=0.
\ee

 Define
\be\label{e:OLTRS}
\ol{T}_{R}(s)=\frac{2}{s}\int_{\frac{s}{2}}^{s}\~{T}_{R,\sigma} d\sigma,\Hs R,s>0.
\ee
Thanks to the monotonicity property \eqref{e:TSM}, it can be easily seen that $\ol{T}_{R}(s)$  is well-defined; furthermore,  the function $\ol{T}_{R}(\.)$ is continuous on $(0,+\8)$ for each fixed $R>0$. Observing that
\bes
\~{T}_{R}(s)=\frac{2}{s}\int_{\frac{s}{2}}^{s}\~{T}_{R}(s) d\sigma\leq\ol{T}_{R}(s)\leq \frac{2}{s}\int_{\frac{s}{2}}^{s}\~{T}_{R,s/2} d\sigma=\~{T}_{R,s/2},
\ees
by \eqref{e:TRSL} we obtain for any fixed $R>0$ that
\be\label{e:T1}
\lim_{s\ra+\8}\ol{T}_{R}(s)=0.
\ee
Let
\bes
T_{R}(s)=\frac{R}{s}+\sup_{\sigma\geq s}\ol{T}_{R}(\sigma).
\ees
Then using \eqref{e:TRM}-\eqref{e:T1} one can easily verify that $T_{R}(s)$  fulfills (i)-(ii). 

\vs
{\bf Step 2.} We construct a nonnegative continuous function $\ol\psi(s,t)$ on $\R_+^2$  which is decreasing in $t$ with $\lim_{t\ra+\8}\ol\psi(s,t)=0$ and strictly increasing in $s$, such that
\be\label{e:y1}
\|y_t\|_{\cC_t}\leq \ol{\psi}(\|\phi\|_{\cC},t)+\zeta\rho,\Hs \forall\,t\geq 0,\,\,y\in \sS(\phi).
\ee

\vs Setting   $t=T_R(s)$ in \eqref{e:y0}, it yields  that for each fixed $R>0$,
 \bes
    \|y_{T_{R}(s)}\|_{\cC_{T_{R}(s)}}\le s+\zeta\rho, \Hs \forall\,s>0,\,\,y\in\sB_R,
    \ees
    or equivalently,
    \be\label{e:4.30}
    \|y_{t}\|_{\cC_{t}}\le \psi_{R}(t)+\zeta\rho, \Hs \forall\,t>0,\,\,y\in\sB_R,
    \ee
where $\psi_{R}(t)=T_{R}^{-1}(t)$ is the {inverse } of $T_{R}(t)$.

\vs
Note that
\be\label{e:4.32}
\lim_{t\ra+\8}{\psi_R(t)=0},\hs\mb{and }\,\lim_{t\ra 0}{\psi_R(t)=+\8}.
\ee
We claim  that $\psi_R(t)$ is strictly increasing in $R$. Indeed, let $s_i=\psi_{R_i}(t)$ ($i=1,2$), where $R_1<R_2$. Then $T_{R_1}(s_1)=T_{R_2}(s_2)=t$. If $s_1\geq s_2$, by monotonicity property of $T_R(s)$ in $R$ and $s$ one  would have
$$
T_{R_1}(s_1)< T_{R_2}(s_1)\leq T_{R_2}(s_2).
$$
This leads to a contradiction. Hence we necessarily have $s_1<s_2$.
\vs

Define
\bes
\~{\psi}(s,t)=\min\{ {\psi_{s}(t)},\a s\},\Hs s,t>0,
\ees
where $\a$ is the same constant as in Theorem \ref{th:1.1}. Clearly $\~\psi(s,t)$ is continuous in  $t$; furthermore, it is decreasing in $t$ and strictly  increasing in $s$.
For each fixed $s>0$,  we infer from \eqref{e:4.32} and the definition of $\~\psi$ that $\~\psi(s,t)=\a s$ for $t$ sufficiently small.
The definition of $\~\psi$ also implies that $\lim_{s\ra0}\~\psi(s,t)=0$ for each fixed $t>0$.
These simple  observations  allow us to define
\be\label{e:4.31}
\~\psi(s,0)=\a s,\hs \~\psi(0,t)=0.
\ee
In view of \eqref{e:4.31}, we also assign $\~\psi(0,0)=0$.

Now we have obtained a function $\~\psi(s,t)$ on $\R_+^2$ which is continuous and decreasing in $t$, and is strictly increasing in $R$. By \eqref{e:4.30} and  Theorem \ref{th:1.1} we deduce that
\be\label{e:y3}
\|y_t\|_{\cC_t}\leq \~{\psi}(\|\phi\|_{\cC},t)+\zeta\rho,\Hs \forall\,t\geq 0,\,\,y\in \sS(\phi).
\ee

By the first relation in \eqref{e:4.32} it is easy to see that $ \lim_{t\ra+\8}\~\psi(s,t)=0$. Thus for any $R>0$, there is $M>0$ such that
$\~\psi(R,t)\leq M$ for all $t\geq 0$. Further by monotonicity property of $\~\psi$  we find that
\be\label{e:4.33}
\~\psi(s,t)\leq M,\Hs \A\,t\geq 0,\,\,0\leq s\leq R.\ee

Define a function $\ol{\psi}$ on $\R_+^2$ as
\bes
\ol{\psi}(s,t)=\int_{s}^{s+1}\~{\psi}(\tau,t)d\tau,\Hs s,t\geq 0.
\ees
Then
\bes
\ol{\psi}(s,t)\geq \int_{s}^{s+1}\~{\psi}(s,t)d\tau=\~{\psi}(s,t),\Hs\A\, s,t\geq 0.
\ees
Hence \eqref{e:y1} holds true.
Clearly $\ol{\psi}(s,t)$ is nonincreasing in $t$. It is also trivial to check that $\ol{\psi}(s,t)$ is strictly increasing in $s$ for each fixed $t>0$.
There remains to check the continuity of $\ol\psi(s,t)$ in $(s,t)$.\vs

By \eqref{e:4.33} one easily verifies that $\ol\psi(s,t)$ is locally Lipschitz in $s$ in a uniform manner with respect to $t\in\R_+$, that is, for any $R>0$, there is $L_R>0$ such that
\be\label{e:4.34}
|\ol{\psi}(s,t)-\ol{\psi}(s',t)|\leq L_R|s-s'|,\Hs\,s,s'\leq R.
\ee
Since {$
\~{\psi}(s,t)\leq \~{\psi}(s,0)=\a s
$}
for all $t\geq 0$, by the continuity of $\ol\psi(s,t)$ in $t$ and the Lebesgue dominated convergence theorem, for each $t_0\geq 0$ one gets that
\be\label{e:y2}
\lim_{t\ra t_0}\ol{\psi}(s,t)=\int_{s}^{s+1}\lim_{t\ra t_0}\~{\psi}(\tau,t)d\tau=\int_{s}^{s+1}\~{\psi}(\tau,t_0)d\tau=\ol\psi(s,t_0),
\ee
and
\be\label{e:y5}
\lim_{t\ra +\8}\ol{\psi}(s,t)=\int_{s}^{s+1}\lim_{t\ra +\8}\~{\psi}(\tau,t)d\tau=0.
\ee
\eqref{e:y2} indicates that $\ol\psi(s,t)$ is continuous in $t$ on $\R_+$. Further making use of \eqref{e:4.34} it can be shown that $\ol\psi(s,t)$ is jointly continuous in $(s,t)$ on $\R_+^2$.

\vs
{\bf Step 3.} The construction of $\b(s,t)$.\vs

For this purpose, we first modify $\ol\psi(s,t)$ to a function $Z(s,t)$ which is strictly monotone in both variables $s$ and $t$ by simply setting
 \bes Z(s,t)=\ol{\psi}(s,t)+e^{-t},\Hs s,t\geq 0.\ees
We infer from \eqref{e:y1}  that
\be\label{e:y4}
\|y\|_{\cC_t}
\leq Z(\|\phi\|_{\cC},t)+\zeta\rho,\Hs \forall\,t\geq 0,\,\,y\in \sS(\phi).
\ee
Now let $\beta(s,t)=\sqrt{\a s}\sqrt{Z(s,t)}$. Then one can easily see that $\beta(s,t)\in\mathcal{KL}$; furthermore,
\bes
\beta(s,t)\geq \min\{\a s,Z(s,t)\},\Hs\A\,s,t\geq 0.\ees
Thus by virtue of  \eqref{e:y4} and Theorem \ref{th:1.1} we deduce  that \eqref{e:ykl} holds true. \hfill$\Box$
\br 
In \cite{HPT} the authors studied a  differential inequality with multiple unbounded delays:
\bes\label{e:4.a3}
D^+y(t)\leq -\vp(t)y+\sum_{k=1}^m \psi_k(t)\sup_{t-r_k(t)\leq s\leq t}y(s)+h(t),\Hs t\geq t_0,
\ees
where $y,\vp,\psi_k$ and $h$ are nonnegative functions, and $t-r_k(t)\ra+\8$ as $t\ra+\8$.
One of the assumptions proposed in \cite{HPT} is
\be\label{e:4.21}
\sup_{g_k(t)\geq t_0}\int_{g_k(t)}^t \vp(s)ds<\8,\Hs k=1,2,\cdots,m,
\ee
where $g_k(t)=t-r_k(t)$; see \cite[pp.567, (A3)]{HPT}. We point out that in case $r_k(t)\ra+\8$ as $t\ra+\8$, this requirement can not be fulfilled even by a constant function $\vp(t)\equiv \a>0$.

We also mention the work \cite{LHS}, where a class of vector-valued Halanay-type inequalities are studied. The authors have given some sufficient conditions to assure exponential decay estimates by introducing the notion of a uniform $M$-matrix. 
\er
\vs
\section{The Case $t-r(t)\geq ct^\de$: A ${(\ln t)^{-p} }$-decay Estimate}\label{s:s5}\Vs
We now impose  a slightly stronger growth restriction on the delay function $r(t)$: there exist $c>0$ and $\delta\in(0,1)$ such that
\be\label{e:rt}
t-r(t)\geq ct^{\delta},\Hs \forall\,t\geq t_*
\ee
for some $t_*\geq 0$. We show that the solutions of \eqref{e0} have a ${(\ln t)^{-p} }$-decay rate provided that $E$ satisfies a uniform decay hypothesis:
\be\label{e4b}
\lim_{t\ra+\8}E(t+s,s)=0\hs \mbox{uniformly w.r.t.}\,\, s\in \mathbb{R}_{+}.
\ee

\bt\label{th:ln} Assume the hypotheses in  \eqref{e1}, \eqref{e:rt} and \eqref{e4b} are fulfilled.
Then  there exist constants $C,p,\nu>0$ such that
\be\label{e:ln}
\begin{aligned}
\|y_t\|_{\cC_t}\leq C\frac{1}{{\ln^{p} (t+e)}}\,\|\phi\|_{\cC}+\nu\rho,\Hs \A\,t\geq 0,\,\,\,y\in \sS(\phi),\,\,\phi\in\cC_+.
\end{aligned}
\ee
\et
\noindent{\bf Proof.}\,\, Since $\kp<1$ ($\kp$ is the constant in \eqref{e1}), we can take an $\ve>0$ sufficiently small to ensure $\kp+\ve<1$. 
Then by \eqref{e4b} there exists $T_{\ve}>1$ such that
\be\label{eg}
E(t+s,s)<\ve,\Hs \forall\,t\geq T_{\ve},\,s\geq 0.
\ee
Define a time sequence $\{T_n\}_{n\geq 0}$ recursively as follows:
\be\label{e:T}
T_0=0,\hs T_{n+1}=\(1+\frac{T_n+T_{\ve}}{c}\)^{1/\delta},
\ee
where $c$ and $\delta$ are the constants in \eqref{e:rt}. We may  assume that $c<1$. Then one can easily  see that the sequence defined above is strictly increasing and satisfies $T_n\ra +\8$ as $n\ra\8$.

Let $y\in \sS(\phi)$. Set \be\label{e:3.4}M_n=\sup_{t\geq T_n}\|y_t\|_{\cC_t},\Hs n\geq 0.\ee
Choose an $N_0>0$ large enough so that $T_n\geq T_{N_0}\geq t_*$ whenever $n\geq N_0$.
For each $n\geq N_0$, let $\tau_{n}=cT_{n+1}^{\delta}-T_{\ve}$. One can verify that $\tau_{n}>T_n$. By \eqref{e:rt} we find that
\bes
t-r(t)\geq ct^{\delta}\geq cT_{n+1}^{\delta}=\tau_{n}+T_\ve,\Hs t\geq T_{n+1},\,n\geq N_0.
\ees
Using \eqref{e0}-\eqref{e1} and \eqref{eg}, we then obtain that for any $\eta\geq T_{n+1}$,
\begin{equation}\label{e:uubd}
\begin{aligned}
y(t)&\leq E(t,\tau_{n})\|y_{\tau_{n}}\|_{\cC_{\tau_{n}}}+\int_{\tau_{n}}^{t}K(t,s)\|y_s\|_{\cC_s} ds +\rho\\
&\leq \ve M_n+\kp M_n+\rho\\
&=\sigma M_n+\rho,\Hs t\in[\eta-r(\eta),\,\eta],
\end{aligned}
\end{equation}
where $\sigma:=\ve+\kp<1$.
Taking the supremum on the left-hand side of \eqref{e:uubd} yields:
\bes
\|y_{\eta}\|_{\cC_{\eta}}\leq \sigma M_n+\rho.
\ees
That is,
\bes
M_{n+1}\leq \sigma M_n+\rho,\Hs n\geq N_0.
\ees
Invoking Theorem \ref{th:1.1}, we deduce by recursion that  for $n\geq N_0+1$,
\bes
\begin{aligned}
M_{n}
&\leq \sigma^{n-N_0}M_{N_0}+\rho\sum_{j=0}^{n-N_0-1}\sigma^j\\
&\leq \sigma^{n-N_0}M_{0}+\rho\frac{1-\sigma^{n-N_0}}{1-\sigma}\\
&\leq \sigma^{n-N_0}\a\|\phi\|_{\cC}+\sigma^{n-N_0}\zeta\rho+\frac{\rho}{1-\sigma}\\
&\leq C_0\sigma^n\|\phi\|_{\cC}+\nu\rho,
\end{aligned}
\ees
where $C_0=\a\sigma^{-N_0}$ and $\nu=\zeta+1/(1-\sigma)$.
For $0\leq n\leq N_0$, we have
\bes
\begin{aligned}
M_n\leq M_0\leq \a\|\phi\|_{\cC}+\nu\rho\leq C_0\sigma^n\|\phi\|_{\cC}+\nu\rho.
\end{aligned}
\ees
Therefore for every $n\geq 0$,
\be\label{e:en}
M_n\leq C_0\sigma^n\|\phi\|_{\cC}+\nu\rho.
\ee
\vs

We claim that one can construct a sequence $\{a_n\}_{n\geq1}$ of the form
\bes
a_n=\(\ln T_1-\frac{\ln (c/2)}{1-\delta}\)\frac{1}{\delta^{n-1}}+\frac{\ln (c/2)}{1-\delta},
\ees
such that
\be\label{e:tan}
\ln T_{n}\leq a_n,\Hs n\geq 1.
\ee
Define a sequence $\{B_n\}_{n\geq 1}$ by
\bes
B_1=T_1=\(1+\frac{T_{\ve}}{c}\)^{1/\delta},\hs B_{n+1}=\(\frac{2B_n}{c}\)^{1/\delta}\,\,(n\geq 1).
\ees
Since $c,\delta\in(0,1)$, the sequence $\{B_n\}_{n\geq 1}$ is increasing and satisfies $B_n\geq c+T_{\ve}$ for all $n\geq 1$. Indeed, we have $B_n\geq B_1>(c+T_{\ve})^{1/\delta}>c+T_{\ve}$, where the last inequality follows from $T_{\ve}>1$.

In what follows we show by induction that
\bes
T_n\leq B_n,\Hs n\geq 1.
\ees
Note that $T_1=B_1$. Now suppose $T_k\leq B_k$ for some $k\geq 1$.  Then we obtain from \eqref{e:T} that
\bes
T_{k+1}=\(1+\frac{T_k+T_{\ve}}{c}\)^{1/\delta}\leq \(1+\frac{B_k+T_{\ve}}{c}\)^{1/\delta}\leq \(\frac{2B_k}{c}\)^{1/\delta}=B_{k+1},
\ees
which completes the induction  step and proves what we desired.

We infer from the definition of $B_n$ that
\be\label{e:5.10}
\ln B_{n+1}=\frac{1}{\delta}\ln \frac{2B_n}{c}=\frac{1}{\delta}\ln B_n-\frac{1}{\delta}\ln \frac{c}{2}, \Hs n\geq 1.
\ee
Let $a_n=\ln B_n\,(n\geq 1)$. Then by \eqref{e:5.10} and some simple computations, we obtain that
 \bes
a_{n}=\(\ln T_1-\frac{\ln (c/2)}{1-\delta}\)\frac{1}{\delta^{n-1}}+\frac{\ln (c/2)}{1-\delta},\Hs n\geq 1.
\ees

Let $t\in(T_n, T_{n+1}]$ for $n\geq 1$. By \eqref{e:tan} one has
\bes
\ln t\leq \ln T_{n+1}\leq a_{n+1}=\(a_1-d\)\frac{1}{\delta^{n}}+d,
\ees
where $a_1=\ln T_1$, and $d=(\ln (c/2))/(1-\delta)$.
Since $a_1-d>0$ (note that $\ln T_1>0$ and $d<0$) and $\ln(1/\delta)>0$ (as $0<\delta<1$), we have
\bes
n\ln\frac{1}{\delta}\geq \ln\(\frac{\ln t-d}{a_1-d}\),
\ees
which implies
\bes
n\geq \frac{\ln (\frac{\ln t-d}{A})}{\ln (1/\delta)},\Hs \mb{where }A=a_1-d.
\ees
Thus we have
\bes
\begin{aligned}
\sigma^n&\leq \sigma^{\frac{\ln (\ln t-d)-\ln A}{\ln(1/\delta)}}\\
&=\exp\(\ln \sigma\.\frac{\ln(\ln t-d)-\ln A}{\ln(1/\delta)}\)\\
&=A^p(\ln t-d)^{-p},\Hs p={\ln\sigma}/{\ln\delta}.
\end{aligned}
\ees
Note that $p>0$ because $\delta,\sigma\in(0,1)$.
Now by the definition of $M_n$ (see \eqref{e:3.4}), we have
\bes
\begin{aligned}
\|y_t\|_{\cC_t}&\leq M_{n}\leq (\mb{by \eqref{e:en}})\\
&\leq  C_0\sigma^{n}\|\phi\|_{\cC}+\nu\rho\\
&\leq C_0A^p(\ln t-d)^{-p}\|\phi\|_{\cC}+\nu\rho.
\end{aligned}
\ees

Noticing that
\bes \lim_{t\ra+\8}\frac{(\ln t -d)^{-p}}{\ln^{-p}(t+e)}=1,\ees
we can pick a sufficiently large $T^*> T_1$ such that
\bes
(\ln t -d)^{-p}\leq 2\ln^{-p}(t+e),\Hs t\ge T^*.
\ees
Then
\bes
\|y_t\|_{\cC_t}\leq 2C_0 A^p\ln^{-p}(t+e)\|\phi\|_{\cC}+\nu\rho,\Hs t\geq T^*.
\ees
On the other hand, for $0\leq t<T^*$, we have
\bes
\begin{aligned}
\|y_t\|_{\cC_t}&\leq \a\|\phi\|_{\cC}+\nu\rho\\
&=\a\ln^{p}(t+e)\ln^{-p}(t+e)\|\phi\|_{\cC}+\nu\rho\\
&\leq \a\ln^{p}(T^*+e)\ln^{-p} (t+e)\|\phi\|_{\cC}+\nu\rho.
\end{aligned}
\ees
Setting $C=\max\{2C_0A^p, \a\ln^{p}(T^*+e)\}$, we then arrive at the following estimate:
\bes
\|y_t\|_{\cC_t}\leq C\ln^{-p} (t+e)\|\phi\|_{\cC}+\nu\rho,\Hs \forall\,t\geq 0.
\ees
This completes the proof of Theorem \ref{th:ln}. \hfill$\square$
\vs
\begin{remark}\label{r:4.7}
We mention that the decay rate in the estimate \eqref{e:ln} generally  depends on the constants $\kp$ and $\delta$. Recall that  $p={\ln \sigma}/{\ln \delta}$. If $\kp<\delta$, then one  can choose a sufficiently small $\ve>0$ such that $\sigma:=\kp+\ve<\delta$. In such a case we have $p> 1$; otherwise one should have $p<1$.
\end{remark}

\section{Asymptotic Stability of M-G Equations}\label{s:6}
  This section is devoted to the stability analysis of the well-known M-G models.
 
\subsection{Asymptotic stability of a general M-G equation}
\vs
Our model  considered here is a general M-G equation with two time-varying delays:
\be\label{e:MG}
\dot x=-a(t)x+b(t)\frac{x(t-r(t))}{1+x(t-h(t))^n},\Hs t\geq 0,
\ee
where $a,b$ are continuous nonegative functions on $\R_+$, $n>0$ is a constant, and $r,h$ are delay functions. This  model was first proposed in \cite{BB} to analyze the effects of maturity time and incubation time.
Our purpose is to  analyze its  asymptotic stability  properties.

Let $\min\{\inf_{t\geq 0}(t-r(t)),\inf_{t\geq 0}(t-h(t))\}=-r^*>-\8$. We complement with  \eqref{e:MG} the  initial condition:
\be\label{e:MGI}
x(t)=\phi(t),\Hs t\in[-r^*,0],
\ee
where $\phi\in\cC_+$ (defined in \eqref{e:c+}). By very standard argument it can be shown that for each $\phi\in \cC_+$, equation \eqref{e:MG} has a unique positive solution $x(t)=x(t;\phi)$ satisfying  \eqref{e:MGI}; see e.g. \cite{BBI}.

For any $t\geq t_0\geq 0$, multiplying both sides of \eqref{e:MG} by $e^{\int_{t_0}^{t}a(s)ds}$ and integrating from $t_0$ to $t$, a standard argument yields that
\be\label{e:3.14}
\begin{aligned}
x(t)\leq E(t,t_0)\|x_{t_0}\|_{\cC_{t_0}}+\int_{t_0}^{t}K(t,s)\|x_s\|_{\cC_s} ds,\Hs \forall\,t\geq t_0\geq 0,
\end{aligned}
\ee
where $\cC_t=C[-r(t),0]$ and
\bes
E(t,s)=e^{-\int_{s}^{t}a(\tau)d\tau},\hs K(t,s)=b(s)E(t,s).
\ees
Since $a(t)\geq0$, we clearly have $\vt:=\sup_{t\geq s\geq 0}E(t,s)=1$. Furthermore, if $\int_{0}^{+\8} a(s) ds=+\infty$ then
\bes\lim_{t\ra+\infty}E(t,s)=0,\Hs \forall\,s\in\mathbb{R}_{+}.\ees

Let $\kp:=\sup_{t\geq 0}\int_{0}^{t}K(t,s) ds$.
Applying Theorems \ref{th:1.1} and \ref{p:3.3}, one easily concludes the validity of the following result.
\begin{theorem}\label{th:MGS}
Suppose $\kp<1$. Then 
\be
\|x(t;\phi)\|\leq \a\|\phi\|_{\cC},\Hs\forall\,t\geq 0,\,\,\phi\in\cC_+,
\ee
where $\a=1/({1-\kp})$.
If we further assume $\int_{0}^{+\8}a(s) ds=+\infty$ and that
\bes t-r(t)\ra+\infty\hs\mb{as }\,t\ra+\infty,\ees then
there exists a class $\mathcal{KL}$-function $\beta(s,t)$ such that
\bes
\|x(t;\phi)\|\leq \beta(\|\phi\|_{\cC},t),\Hs \forall\, t\geq 0,\,\,\phi\in\cC_+.
\ees
\end{theorem}

Now we impose on  $a(t)$ a slightly stronger hypothesis:
\begin{enumerate}
\item[({\bf A0})]$\int_{s}^{t+s} a(\tau) d\tau \ra+\infty$ as $t\ra+\infty$ uniformly with respect to $s\in\mathbb{R^{+}}$.
\end{enumerate}
Then it is easy to see that $E(t,s)$ fulfills the requirement in \eqref{e4b}. Thanks to Theorem \ref{th:ln}, one can immediately  obtain an explicit $\mu$-stability result for the zero solution of system \eqref{e:MG}:
\begin{theorem}
Assume $\kp<1$, and that $a(t)$ satisfies (A1). If there is $c>0$ and $\delta\in (0,1)$ such that
\bes t-r(t)\geq ct^{\delta},\Hs t>t_0\ees for some $t_0>0$, then
 there exist constants $M,p>0$ such that
\bes
\|x(t;\phi)\|\leq M\|\phi\|_{\cC}\ln^{-p}(e+t),\Hs \forall\,t\geq 0.
\ees
\end{theorem}
\br Note that we do not need to impose on the second delay function any requirement.
\er
\br If $a(t)$ and $b(t)$ satisfies that
\be\label{e:7.5}b(t)\leq qa(t),\Hs \A\,t\geq 0,\ee where $q<1$ is a positive number, then one can easily deduce that
\bes
\begin{aligned}
\kp:=\sup_{t\geq 0}\int_{0}^{t}K(t,s)ds
&\leq\sup_{t\geq 0}\int_{0}^{t}q a(s)E(t,s)ds\\
&=q\sup_{t\geq 0}(1-e^{-\int_0^t a(\tau)d\tau})\leq q< 1.
\end{aligned}
\ees
In a recent paper \cite{TYX}, the authors considered such a system with $a(t)=\beta(t)$, $b(t)=q\b(t)$ and bounded delay $r(t)$. The boundedness of solutions $x(t;\phi)$ and the global asymptotic stability for the zero solution of system \eqref{e:MG}-\eqref{e:MGI} were established under the assumptions that $\b(t)$ has a positive lower bound and $0<q\leq 1$.
Note that in case $q<1$, we have removed the above mentioned requirement on $\b(t)$ and obtained some refined results concerning the asymptotic stability of the zero solution of the system.

A typical example satisfying \eqref{e:7.5} is the M-G equation considered in \cite[Example 2.2]{HPT}, where
\be\label{e:7.6}
a(t)=\frac{1}{\sqrt{1+t}},\hs b(t)=\frac{1}{2({1+\sqrt t})}\,.
\ee
\er

\noindent{\bf { Example 6.1.}}
\be\label{e:MGEx}
\dot x=-\(\frac{1}{\sqrt{1+t}}+\sin t\)x+\frac{0.5}{\sqrt{1+t}}\,\frac{x(t-\sqrt t)}{1+x(t-\sqrt t)^n},\Hs t\geq 0,
\ee
\be
x(t)=1,\,0.5,\Hs t\in[-1,0].
\ee

\begin{figure}
  \centering
  \includegraphics[width=15cm]{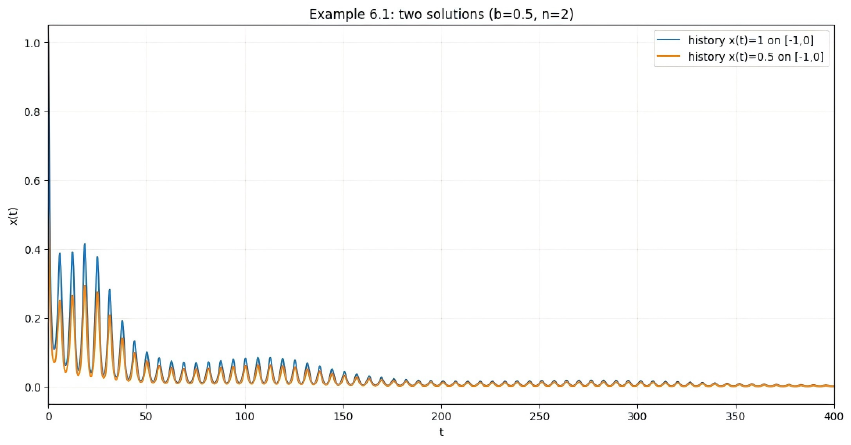}\\
  \caption{Numerical simulation of Example 6.1}\label{N6-1}
\end{figure}

\br\label{r:4.1}In \cite[Theorem 2.3]{Wen} the authors have established some uniform decay estimates quite similar to the one  in Theorem \ref{th:1.2}  for differential inequality
\bes
y'(t)\leq -a(t)y+b(t)\|y_t\|_{\cC_t}+h(t),\Hs t\geq t_0.
\ees
One assumption used therein  is as below: there exists $\sig>0$  such that
\bes\label{e:4.a1}
a(t)\geq b(t)+\sig,\Hs t\geq t_0.
\ees
It can be easily seen that this requirement is not satisfied by the functions  as given in \eqref{e:7.6}.
\er

\subsection{Asymptotic behavior of an abstract M-G equation}
\vs
As our second example illustrating the application of the Gronwall-Bellman inequality \eqref{e0}, we consider the abstract {M-G} M-G equation as below:
\be\label{e:7.7}
\dot x=-f(x)+g(x(t-r(t))).
\ee
 Here  $f,g:[a,b]\ra\R$ are continuous functions satisfying that
 \be\label{e:7.8}
f(0)=0=g(0),\hs xf(x)>0\mb{ for }x\ne0,
\ee and $r(t)$ is a delay function. Suppose $t-r(t)\ra+\8$ as $t\ra+\8$. In \cite[Sect. 7]{BBI} it was  conjectured that all solutions $x(t)$ of \eqref{e:7.7} with $a\leq x(t)\leq b$ tends to $0$ as $t\ra+\8$ if
\be\label{e:7.9}
0<\inf_{x\in[a,b]}\frac{f(x)}{x}\leq \sup_{x\in[a,b]}\frac{f(x)}{x}<+\8,\hs \sup_{x\in[a,b]}\frac{|g(x)|}{f(x)}<1.
\ee
Here we give a positive answer to this open problem under the following assumptions:
\benu
\item[{\bf(C1)}] $f\in C^1$, and  $f'(x)>0$ for all $x\in[a,b]$, $x\ne 0$.
\item[{\bf(C2)}]  $|f(x)|\ra +\8$ as $|x|\ra +\8$.
\item[{\bf(C3)}] There exists $0<q<1$ such that
\bes |g(x)|\leq q|f(x)|,\Hs \A \,x\in [a,b].\ees
\eenu
\bt Assume $(C1)-(C3)$. Then  for every solution $x(t)$ of \eqref{e:7.7} with $a\leq x(t)\leq b$,
\bes \lim_{t\ra+\8}x(t)=0.\ees
\et
\noindent{\bf Proof.} Let $x(t)$ be a solution of \eqref{e:7.7}, $a\leq x(t)\leq b$. Set $y(t)=\(f(x(t))\)^2$. Then
\bes \ba{ll}
\dot y=2f(x)f'(x)\dot x&=2f(x)f'(x)(-f(x)+g(x(h(t))))\\[1ex]
&=-2f'(x)y+2f'(x)f(x)g(x(h(t))),
\ea
\ees
where $h(t)=t-r(t)$. By (C3) we have
\bes
f(x)g(x(h(t)))\leq |f(x)|\,|g(x(h(t)))|\leq q |f(x)|\,|f(x(h(t)))|\leq q \|y_t\|_{\cC_t}.
\ees
Therefore
\be\label{e:7.11}
\dot y\leq -\a(t)y+q\a(t) \|y_t\|_{\cC_t},\hs\mb{where }\a(t)=2f'(x(t)).
\ee

Let \bes
E(t,s)=e^{-\int_{s}^{t}\a(\tau)d\tau},\hs K(t,s)=q\a(s)E(t,s).
\ees
Multiplying \eqref{e:7.11} by $e^{\int_{t_0}^{t}\a(s)ds}$ and integrating over $[t_0,t]$, one finds that \eqref{e:3.14} holds true for $y$. It is trivial to  verify that
\bes
\kp=\sup_{t\geq 0}\int_0^tK(t,s)ds\leq q<1.
\ees
Hence by Theorem \ref{th:1.1} we deduce that
\be\label{e:7.13}
y(t)\leq c_0 \|y_0\|_{\cC^*},\Hs t\geq 0,
\ee
where $c_0=1/(1-q)$, and $\cC^*=C[-r^*,0]$.
Further by \eqref{e:7.13}  and (C2) we deduce that $x(t)$ is bounded on $[-r^*,\8)$, i.e., there is $M>0$ such that
\bes
|x(t)|\leq M,\Hs t\geq -r^*.
\ees

Now two cases may occur.
\vs
Case 1). ``$\int_0^{+\8}\a(t)dt=+\8$''. In this case we have $\lim_{t\ra+\8}E(t,s)=0$. Therefore  by Theorem \ref{th:1.2} one concludes that $y(t)\ra 0$ as $t\ra+\8$. It then follows that $x(t)\ra 0$ as $t\ra+\8$.
\vs
Case 2).\, ``$\int_0^{+\8}\a(t)dt<+\8$''. In such a case we claim that for any $\ve>0$,
\be\label{e:7.15}
|\{t\in\R_+:\,\,|x(t)|\geq \ve\}|<+\8,
\ee
where $|D|$ denotes the measure of a set $D\subset \R$. Indeed, suppose this was false for some $\ve_0>0$. Then since $f'(x)$ has positive lower bound on $\{s:\,\,\ve_0\leq |s|\leq M\}\cap [a,b]$, we would have $\int_0^{+\8}\a(t)dt=+\8$, which leads to a contradiction and proves our claim.

Next,  we check that $\lim_{t\ra+\8}x(t)=0.$
Set
\bes
M_1=\max_{|u|,|v|\leq M}(|f(u)|+|g(v)|).
\ees
Then by equation \eqref{e:7.7} we have $|\dot x(t)|\leq M_1$ for all $t\geq 0$. Now let $\ve>0$ be given arbitrary. Then by \eqref{e:7.15} there exists $t_0>0$ such that
\be\label{e:7.17}
|\{t\geq t_0:\,\,|x(t)|\geq \ve\}|<\ve/M_1.
\ee
This implies that for any  $t\geq t_0$, there is $\tau\geq t_0$ with $|t-\tau|<\ve/M_1$ such that $|x(\tau)|<\ve$. Hence
\bes
|x(t)|\leq |x(\tau)|+|x(t)-x(\tau)|\leq \ve+|\dot x(\xi)||t-\tau|<2\ve.
\ees
Thus we conclude that
\bes
|x(t)|<2\ve,\Hs \A\,t\geq t_0.
\ees
This proves what we desired. \hfill$\Box$

\section{Stability Analysis of the C-G Neural Networks}\label{s:app}
\subsection{Model description and preliminaries}
\vs
Our model considered here is the following Cohen-Grossberg one which was introduced to describe memristor neural networks (see e.g. \cite{AW1}):
\be\label{e:nn0}
\begin{aligned}
\dot{x}_{i}(t)&=a_i(x_i(t))[-d_i(t)x_i(t)+\sum_{j=1}^{n}\delta_{ij}(x_{j}(t))f_{1j}(x_{j}(t))\\
&\hs+\sum_{j=1}^{n}\lambda_{ij}(x_j(t-r_{j}(t)))f_{2j}(x_{j}(t-r_{j}(t)))+u_i(t)],
\end{aligned}\Hs t>0,\,\,\,i\in \mathscr{N}_n,
\ee
where  $\mathscr{N}_n=\{1,2,\cdots,n\}$. Here, $x_{i}(t)$ represents the state of the $i$-th neuron; $a_i(x_i(t))$ denotes the amplification function and $d_i(t)>0$ is the self-feedback function; $f_{1j}(\.)$ and $f_{2j}(\.)$ are the activation functions; and $u_{i}(t)$ stands for the admissible input function to the $i$-th neuron. The function $r_{j}(t)>0$ is the time-varying delay. And the connection weights $\delta_{ij}(\.)$ and $\lam_{ij}(\.)$ are given by
\bes
\delta_{ij}(s)=\left\{
\begin{aligned}
&\delta_{ij}^*,\hs |s|\leq S_{j},\\
&\delta_{ij}^{**},\hs |s|>S_{j},
\end{aligned}
\right.
\hs\,\,
\lambda_{ij}(s)=\left\{
\begin{aligned}
&\lambda_{ij}^*,\hs |s|\leq S_j,\\
&\lambda_{ij}^{**},\hs |s|>S_j,
\end{aligned}
\right.
\ees
where the switching jumps $S_{j}>0$ and the constants $\delta_{ij}^*,\delta_{ij}^{**},\lambda_{ij}^*,\lambda_{ij}^{**}$ ($i,j\in\mathscr{N}_n$)
are all given.

Since \eqref{e:nn0} is a discontinuous system, we usually need to embed it into a suitable differential inclusion so that one can apply the well-developed theory of differential inclusions and set-valued mappings to study its well-posedness and qualitative properties.
For this purpose,  we set
\bes\ol{\delta}_{ij}=\max\{\delta_{ij}^*,\delta_{ij}^{**}\},\hs \ul{\delta}_{ij}=\min\{\delta_{ij}^*,\delta_{ij}^{**}\},\ees
\bes\ol{\lam}_{ij}=\max\{\lam_{ij}^*,\lam_{ij}^{**}\},\hs \ul{\lam}_{ij}=\min\{\lam_{ij}^*,\lam_{ij}^{**}\},\ees and
\bes\~{\delta}_{ij}=\max\{|\delta_{ij}^*|,|\delta_{ij}^{**}|\},\hs \~{\lam}_{ij}=\max\{|\lam_{ij}^*|,|\lam_{ij}^{**}|\},\ees
where  $i,j\in\mathscr{N}_n$. Define
\bes
\mb{co}[\delta_{ij}(s)]=\left\{
\begin{aligned}
\delta_{ij}^*,\hs&|s|<S_j,\\
[\ul{\delta}_{ij},\ol{\delta}_{ij}],\hs&|s|=S_j,\\
\delta_{ij}^{**},\hs&|s|>S_{j},
\end{aligned}
\right.
\hs\,\,
\mb{co}[\lambda_{ij}(s)]=\left\{
\begin{aligned}
\lambda_{ij}^*,\hs&|s|<S_j,\\
[\ul{\lam}_{ij},\ol{\lam}_{ij}],\hs&|s|=S_j,\\
\lam_{ij}^{**},\hs&|s|>S_{j}.
\end{aligned}
\right.
\ees
Then  we can reformulate  system \eqref{e:nn0}  as follows:
\be\label{e:in}
\begin{aligned}
\dot{x}_i(t)&\in a_{i}(x_i(t))[-d_i(t)x_i(t)+\sum_{j=1}^n\mb{co}[\delta_{ij}(x_{j}(t))]f_{1j}(x_{j}(t))\\
&\hs+\sum_{j=1}^n\mb{co}[\lambda_{ij}(x_{j}(t-r_{j}(t)))]f_{2j}(x_{j}(t-r_{j}(t)))+u_i(t)],
\end{aligned}\Hs t>0,\,\,\,i\in \mathscr{N}_n.
\ee

We impose  on system \eqref{e:nn0} the following basic assumptions:
\begin{enumerate}
\item[{\bf(H1)}] For each $i\in\mathscr{N}_n$, the functions $a_{i}(\.)$ and $d_i(\.)>0$ are continuous on $\R$, and  \bes 0<\ul{a}_i\leq a_i(s)\leq \ol{a}_i,\Hs s\in\mathbb{R}.\ees
\item[{\bf(H2)}]For each $i\in\mathscr{N}_n$, the activation functions satisfy $f_{1i}(0)=f_{2i}(0)=0$ and are Lipschitz continuous, i.e., there exists $L_{1i}, L_{2i}>0$ such that for all $s_1,s_2\in\R$
    \bes
|f_{1i}(s_1)-f_{1i}(s_2)|\leq L_{1i}|s_1-s_2|,\hs
|f_{2i}(s_1)-f_{2i}(s_2)|\leq L_{2i}|s_1-s_2|.
\ees
\item[{\bf(H3)}]The delay function $r_{i}(t):[0,\8)\ra[0,\8)$ is continuous and satisfies
\bes
\min_{i\in\mathscr{N}_n}\inf_{t\geq0}\{t-r_i(t)\}:=-r^*>-\8.
\ees
\end{enumerate}

Throughout this section, solutions of system \eqref{e:nn0} are always interpreted  in the Filippov's sense.
\bd Given an admissible input $u$ and $T>0$, a {\em solution}
of \eqref{e:nn0} on $[-r^*,T)$  
is a continuous vector-valued function $x(t)$ on $[-r^*,T)$, which is absolutely continuous on every compact interval of $[0,T)$ and satisfies \eqref{e:in} for a.e. $t\in [0,T)$.\ed

\br\cite{Aubin} A vector-valued function $x(t)=(x_1(t),\cdots,x_n(t))^T$ being a solution of system \eqref{e:in} is equivalent to the existence of measurable selections
\bes\hat{\delta}_{ij}(x_{j}(t))\in \mb{co}[\delta_{ij}(x_j(t))],\hs \hat{\lam}_{ij}(x_{j}(t-r_j(t)))\in \mb{co}[\lam_{ij}(x_j(t-r_j(t)))]\ees for all $i\in\mathscr{N}_n$ such that
\be\label{e:mse}
\begin{aligned}
\dot{x}_i(t)&=a_{i}(x_i(t))[-d_i(t)x_i(t)+\sum_{j=1}^n\hat{\delta}_{ij}(x_{j}(t))f_{1j}(x_{j}(t))\\
&\hs+\sum_{j=1}^n\hat{\lambda}_{ij}(x_{j}(t-r_{j}(t)))f_{2j}(x_{j}(t-r_{j}(t)))+u_i(t)].
\end{aligned}
\ee
\er

Let $\cC^n=C([-r^*,0],\R^n)$. Given $\phi\in\cC^n$ and $u\in\sU$, denote $ x(t;\phi,u)$ any solution $x(t)$ of \eqref{e:nn0} with input $u$ and initial value
\bes
x(s)=\phi(s),\Hs s\in[-r^*,0].
\ees

Under the assumptions (H1)-(H3), a slight modification of the method used in \cite[Theorem 1]{AW1} yields the following result concerning the well-posedness of system \eqref{e:nn0}.
\bt\label{l:e}
Assume (H1)-(H3) hold and that
\bes f_{lj}(\pm S_j)=0,\Hs j\in\mathscr{N}_n,\,\,l=1,2.\ees Then for any admissible input $u\in\sU$ and initial data $\phi\in \cC^n$, system \eqref{e:nn0} admits a unique solution $x(t)=x(t;\phi,u)$ on $[-r^*,+\8)$.
\et

\subsection{Stability analysis for system \eqref{e:nn0}}\label{s:5.2}
\vs
Multiplying both sides of \eqref{e:mse} by $x_{i}(t)$, we obtain
\bes
\begin{aligned}
\frac{1}{2}\frac{d}{dt}|x_i(t)|^2&=x_i(t)a_{i}(x_i(t))\,\(-d_i(t)x_i(t)+\sum_{j=1}^n\hat{\de}_{ij}(x_j(t))f_{1j}(x_j(t))\right.\\
&\hs\left.+\sum_{j=1}^n\hat{\lam}_{ij}(x_j(t-r_j(t)))f_{2j}(x_j(t-r_j(t)))+u_i(t)\).
\end{aligned}
\ees
Furthermore, under the assumptions (H1)-(H3), we can derive that
\be\label{e:ixi}
\begin{aligned}
\frac{1}{2}\frac{d}{dt}|x_i(t)|^2&\leq -d_i(t)\ul{a}_i|x_{i}(t)|^2+|x_i(t)a_i(x_i(t))\sum_{j=1}^n\hat{\de}_{ij}(x_{j}(t))f_{1j}(x_j(t))|\\
&\hs +|x_i(t)a_i(x_i(t))\sum_{j=1}^n\hat{\lam}_{ij}(x_j(t-r_j(t)))f_{2j}(x_j(t-r_j(t)))|+|x_i(t)a_i(x_i(t))u_i(t)|\\
&\leq -d_i(t)\ul{a}_i|x_i(t)|^2+\ol{a}_i\sum_{j=1}^n\~{\de}_{ij}L_{1j}|x_j(t)||x_i(t)|\\
&\hs+\ol{a}_i\sum_{j=1}^n\~{\lam}_{ij}L_{2j}|x_j(t-r_j(t))||x_i(t)|+\ol{a}_i
|x_i(t)||u_i(t)|\\
&\leq -d_{i}(t)\ul{a}_i|x_i(t)|^2+\frac{\ol{a}_i}{2}\sum_{j=1}^n\~{\de}_{ij}L_{1j}(|x_j(t)|^2+|x_i(t)|^2)\\
&\hs +\frac{\ol{a}_i}{2}\sum_{j=1}^n\~{\lam}_{ij}L_{2j}(|x_j(t-r_j(t))|^2+|x_i(t)|^2)+\frac{\ol{a}_i}{2}(|x_i(t)|^2+|u_i(t)|^2).
\end{aligned}
\ee

Let $L_1=\max_{1\leq j\leq n} \{L_{1j}\},$ $L_2=\max_{1\leq j\leq n} \{L_{2j}\},$ and
\bes\ol{a}=\max_{1\leq i\leq n}\{\ol{a}_i\},\hs \ul{a}=\min_{1\leq i\leq n}\{\ul{a}_i\},\hs \ol{\de}=\max_{1\leq i,j\leq n}\{\~{\de}_{ij}\},\hs \ol{\lam}=\max_{1\leq i,j\leq n}\{\~{\lam}_{ij}\}.\ees
Then, by \eqref{e:ixi} we can derive that
\be\label{e:xi}
\begin{aligned}
\frac{d}{dt}|x_i(t)|^2&\leq-(2d_i(t)\ul{a}-\ol{a}\ol{\delta}L_1n-\ol{a}\ol{\lam}L_2n-\ol{a})|x_i(t)|^2\\
&\hs+\ol{a}\ol{\de}L_1\sum_{j=1}^n|x_j(t)|^2+\ol{a}\ol{\lam}L_2\sum_{j=1}^n|x_j(t-r_j(t))|^2+\ol{a}|u_i(t)|^2
\end{aligned}
\ee
Let $A_i(t):=2d_i(t)\ul{a}-\ol{a}\ol{\delta}L_1n-\ol{a}\ol{\lam}L_2n-\ol{a}$. Taking the sum of \eqref{e:xi} for $i$ from $1$ to $n$, we obtain
\bes
\begin{aligned}
\frac{d}{dt}\sum_{i=1}^n|x_i(t)|^2&\leq -\sum_{i=1}^{n} A_i(t)|x_i(t)|^2+\ol{a}\ol{\de}L_1n\sum_{i=1}^n|x_i(t)|^2\\
&\hs+\ol{a}\ol{\lam}L_2n\sum_{i=1}^n|x_{i}(t-r_i(t))|^2+\ol{a}\sum_{i=1}^n|u_i(t)|^2,
\end{aligned}
\ees
that is,
\be\label{e:xt}
\begin{aligned}
\frac{d}{dt}\|x(t)\|^2&\leq -\sum_{i=1}^{n} (A_i(t)-\ol{a}\ol{\de}L_1n)|x_i(t)|^2+\ol{a}\ol{\lam}L_2n\sum_{i=1}^n|x_i(t-r_i(t))|^2+\ol{a}\|u(t)\|^2\\
&\leq -A(t)\|x(t)\|^2+\ol{a}\ol{\lam}L_2n\sup_{s\in[-\hat r(t),0]}\|x(t+s)\|^2+\ol{a}\|u(t)\|^2.
\end{aligned}
\ee
Here
\bes A(t)=\min_{1\leq i\leq n}\{A_i(t)-\ol{a}\ol{\de}L_1n\},\hs \hat r(t)=\max_{1\leq i\leq n}r_i(t).\ees
\vs

Define two functions $E(t,s)$ and $K(t,s)$ on $\R_+^2$ as follows:
\bes E(t,s)=\exp\(-\int_s^t A(\sigma) d\sigma\),\hs K(t,s)=\ol{a}\ol{\lam}L_2n E(t,s),\Hs (t,s)\in \R_+^2,\ees
and let
\bes \vt=\sup_{t\geq s\geq 0}E(t,s),\hs \kp=\sup_{t\geq 0}\int_{0}^t K(t,s) ds.\ees
For any $t\geq\eta\geq 0$, multiplying \eqref{e:xt} by $E(t,\eta)^{-1}=\exp(\int_\eta^t A(s) ds)$, we obtain that
\be\label{e:xE}
\frac{d}{dt}\(\|x(t)\|^2 E(t,\eta)^{-1}\)\leq \ol{a}\ol{\lam}L_2n\(\sup_{s\in[-\hat r(t),0]}\|x(t+s)\|^2 E(t,\eta)^{-1}\)+\ol{a}E(t,\eta)^{-1}\|u(t)\|^2.
\ee
Let $y(t)=\|x(t)\|^2$. For $t\geq 0$, define $\|y_{t}\|_{\cC_t}=\sup_{s\in[-\hat r(t),0]}\|x(t+s)\|^2$ . 
Integrating \eqref{e:xE} with respect to $t$ from $\eta$ to $t$ yields
\be\label{e:xPF}
\begin{aligned}
y(t)&\leq y(\eta)E(t,\eta)+\ol{a}\ol{\lam}L_2n\int_{\eta}^t\|y_s\|_{\cC_s}E(s,\eta)^{-1}E(t,\eta)ds+\ol{a}\int_{\eta}^t E(s,\eta)^{-1}E(t,\eta)\|u(s)\|^2 ds\\
&\leq \|y_\eta\|_{\cC_\eta}E(t,\eta)+\int_{\eta}^t\|y_s\|_{\cC_s}K(t,s) ds+\ol{a}\int_{\eta}^t\|u(s)\|^2E(t,s)ds,\\
&\leq \|y_\eta\|_{\cC_\eta}E(t,\eta)+\int_{\eta}^t\|y_s\|_{\cC_s}K(t,s) ds+\rho, \hs t\geq \eta\geq 0.
\end{aligned}
\ee
where $\rho=\sup_{t\geq\eta\geq0}\ol{a}\int_{\eta}^t\|u(s)\|^2E(t,s)ds$.

Here we have used the simple observation that $E(t,\eta)E(s,\eta)^{-1}=E(t,s)$.
\vs

Assume that $A(t)$ satisfies the following hypothesis:
\begin{enumerate}
\item[{\bf(A1)}] There exist constants $\a>0$ and $\b\geq 0$ such that   \bes \int_{s}^{t}A(\sigma)d\sigma\geq \a (t-s)-\beta,\Hs t\geq s\geq 0.\ees
\end{enumerate}
This requirement is naturally satisfied by functions $A(t)$ arising in numerous applications. A typical class is that of periodic functions as used in \cite{Bai1,Tan,Zhang} etc. For instance, let  \bes A(t)=\a+p(t),\ees
where $\a>0$ and $p(t)$ is an $\w$-periodic function. Set
\bes
I=\int_0^{\w}p(\sigma) d\sigma,\hs I^-=\int_{0}^{\w}p^-(\sigma)d\sigma,
\ees
where $p^-(\sigma)=\max\{-p(\sigma),0\}$ is the negative part of $p(\sigma)$.
Suppose that $I\geq 0$. Then
\bes
\begin{aligned}
\int_{s}^{t}p(\sigma) d\sigma&=\int_{s}^{m_t\w+s}p(\sigma) d\sigma+\int_{m_t\w+s}^t p(\sigma) d\sigma\\
&=m_tI+\int_{m_t\w+s}^tp(\sigma) d\sigma\\
&\geq m_tI-\int_{m_t\w+s}^t p^{-}(\sigma) d\sigma\\
&\geq -I^-,\hs \A\,t\geq s\geq 0,
\end{aligned}
\ees
where $m_t=\lfloor (t-s)/\w \rfloor$ and $\lfloor \.\rfloor$ denotes the floor function. Consequently, we conclude that $A(t)$ satisfies $(A1)$ with $\beta=I^-$.

It is trivial to verify that
\bes \lim_{t\ra+\8}E(t+s,s)=0\hs\mbox{uniformly w.r.t.}\,\,s\in\R,\ees
and
\bes
\kp\leq \frac{1}{\a}e^\b \bar a\bar\lam L_2 n:=\kp^*,\hs \rho\leq \frac{1}{\a}e^\beta\ol{a}\|u\|_{\8}^2.
\ees
Applying Theorems \ref{th:1.1}, \ref{p:3.3} and \ref{th:ln} to \eqref{e:xPF}, one immediately obtains the following results.
\bt\label{t:7.4} Assume  the hypothesis in (A1).
 Then system \eqref{e:nn0} has the BIBS property provided that $\kp^*<1$. More precisely, there exist constants $c_1,c_2>0$ such that
\be\label{e:bibs}
\|x(t;\phi,u)\|\leq c_1\|\phi\|_{\cC^n}+c_2\|u\|_{\8},\Hs \A\,t\geq 0,\,\,\,\phi\in \cC^n,\,\,u\in\sU,
\ee
where $c_1^2=2\max\{\vt/(1-\kp^*),1\}$ and $c_2^2={2\ol{a}e^{\b}}/(\a-\a\kp^*)$.
\et
\bt\label{th:ir} Assume (A1) is fulfilled, and that $\kp^*<1$. If
\be\label{e6.10}t-\hat r(t)\rightarrow +\8\hs\mb{as }\,t\ra +\8,\ee  then  system \eqref{e:nn0} is ISS:  there exists a $\mathcal{KL}$-function $\beta(s,t)$ such that 
\bes
\|x(t;\phi,u)\|\leq \beta(\|\phi\|_{\cC^n},t)+ c_2\|u\|_{\8},\Hs \A\,t\geq 0,\,\,\,\phi\in \cC^n,\,\,u\in\sU,
\ees
where $c_2$ is the same as in Theorem \ref{t:7.4}.
\et
\begin{remark}
By virtue of Theorem \ref{th:eee}, we deduce that under the hypotheses of Theorem \ref{th:ir}, system \eqref{e:nn0} enjoys the converging input-converging state (CICS) property and is globally asymptotically stable in the absence of an input (0-GAS).
Moreover, Theorem \ref{th:1.2} implies that it also has the linear uniform asymptotic gain (LUAG) property.

\end{remark}
\bt\label{p:pd}  Assume (A1) is fulfilled, and that $\kp^*<1$. If there exist $c>0$ and $0<\delta<1$  such that
\be\label{e:rt0}
t-\hat r(t)\geq ct^{\delta},\Hs\forall\,t\geq t_*,
\ee
 then \eqref{e:nn0} is $\mu$-ISS with $\mu(t)=\ln^{p_0}(t+e)$ for some $p_0>0$. Specifically, there exist $b_1,b_2>0$ such that
\bes
\|x(t;\phi,u)\|\leq b_1\|\phi\|_{\cC^n}\mu^{-1}(t)+b_2\|u\|_{\8},\Hs \A\,t\geq 0,\,\,\,\phi\in \cC^n,\,\,u\in\sU.
\ees
\et

\vs
\subsection{Some remarks}\vs
\begin{remark}
The ISS property of C-G neural networks was investigated by many authors especially in the case where $r(t)$ is bounded; see e.g. \cite{LZC,AW2,ZKD} etc., where it was also required that
$
\dot{r}_i(t)\leq r_0<1$ for all $i\in \mathscr{N}_n.$
The methods therein rely on the construction of suitable  
Lyapunov functionals with delays. For systems with unbounded delay, such  methods seem to be inapplicable.

In contrast, we neither require the boundedness of delay functions   nor their  differentiability.
\er

\begin{remark}For systems without inputs, $\mu$-ISS reduces to the  $\mu$-stability, which was studied by many authors for systems with unbounded time-varying delay; see e.g. \cite{CL,CTP,CWGBH,FCJ,wl} and references cited therein. Here by applying the retarded Gronwall-Bellman-type inequality we have provided an alternative effective way to deal with such problems, which even allows us to obtain more explicit results in some circumstances.

For instance, in \cite{CTP} the authors investigated a class of neural network systems with unbounded time-varying delay and constant inputs. If $u_i(t)\equiv u_i$ and $d_i(t)\equiv d_i$ in system \eqref{e:mse}, then under the hypothesis $\kp^*<1$, applying the results in \cite{CTP} to \eqref{e:mse} one can obtain the following results:

\begin{enumerate}
\item[(i)]\, If $t-r_i(t)\geq t/\ln t$ ($\A\,i\in\mathscr{N}_n$) for $t$ sufficiently large, then the zero solution of system \eqref{e:mse} without inputs is (globally)  $\mu$-stable with $\mu(t)=O(\ln (e+t))$; and
\item[(ii)]\,if there is $0<\delta<1$ such that $t-r_i(t)\geq t^{\delta}$ ($\A\,i\in\mathscr{N}_n$) for $t$ sufficiently large, then the zero solution of system \eqref{e:mse} without inputs is (globally)  $\mu$-stable with
$
\mu(t)=O(\ln\ln (e+t));
$
\end{enumerate}

On the other hand, 
in the first case  (i), observing that  for any $\delta\in(0,1)$,
\be\label{e:rt1}
\lim_{t\ra+\8}\frac{(t/\ln t)}{t^{\delta}}=\lim_{t\ra+\8}\frac{t^{1-\delta}}{\ln t}=+\infty,
\ee
it is trivial to see that $\frac{t}{\ln t}\geq t^{\delta}$ for $t$ sufficiently large. Thus by  Theorem \ref{p:pd} we deduce that the zero solution of system \eqref{e:mse} without inputs is  $\mu$-stable with
$
\mu(t)=O(\ln^{p_0} (e+t)).
$
It is interesting to note that since $\kp<1$ and $\delta\in (0,1)$ is arbitrary, one may take a $\delta$ sufficiently close to $1$ so that $\kp<\delta^2$. Then by virtue of Remark \ref{r:4.7}, \eqref{e:xPF} and Theorem \ref{p:pd} we deduce that  $p_0>1$.
Hence our results yields  a better decay estimate.
A similar remark holds true in the second case (ii).

Another merit of the result in Theorem \ref{p:pd} is that the dependence of the decay rate on the initial data is clearly described.
\end{remark}

\Vs
\noindent{\bf References}\Vs
\end{document}